\documentclass[11pt,reqno]{amsart}
\usepackage[a4paper,textwidth=151mm,textheight=224mm,centering]{geometry}
\usepackage{amsmath,amssymb,mathtools}
\usepackage{microtype}
\usepackage[hidelinks,bookmarksnumbered]{hyperref}
\hypersetup{pdftitle={The one-sided A2 theorem via sparse domination},pdfauthor={}}
\newtheorem{theorem}{Theorem}[section]
\newtheorem{lemma}[theorem]{Lemma}

\theoremstyle{remark}

\numberwithin{equation}{section}
\newcommand{\R}{\mathbb R}
\newcommand{\ind}{\mathbf 1}
\newcommand{\avg}[2]{\langle #1\rangle_{#2}}
\newcommand{\B}{\mathcal B}
\newcommand{\Sfam}{\mathcal S}

\newcommand{\Asaw}{A_2^{-}}
\DeclareMathOperator*{\esssup}{ess\,sup}
\title{The one-sided \texorpdfstring{$A_2$}{A2} theorem via sparse domination}

\author[A.K. Lerner]{Andrei K. Lerner}
\address[A.K. Lerner]{Department of Mathematics,
Bar-Ilan University, 5290002 Ramat Gan, Israel}
\email{lernera@math.biu.ac.il}

\thanks{The author was supported by Israel Science Foundation grant no. 807/26.}

\begin{document}
\begin{abstract}
We obtain a full analogue of the $A_2$ theorem for one-sided Calder\'on--Zygmund operators $T$ on the real line whose kernels $K(x,y)$ have a Dini modulus of continuity and vanish for $y>x$. The $L^2(w)$ operator norm of $T$ is bounded by a constant multiple of the one-sided characteristic $[w]_{A_2^-}$. For $1<p<\infty$, one-sided extrapolation gives the corresponding $L^p(w)$ bound with exponent $\max\{1,1/(p-1)\}$ on $[w]_{A_p^-}$. This exponent is sharp for every $1<p<\infty$. The proof is based on a one-sided form of sparse domination.
\end{abstract}


\maketitle
\enlargethispage{6pt}

\section{Introduction}
In this paper we consider one-sided Calder\'on--Zygmund operators $T$ on the real line whose associated kernels satisfy
\[
K(x,y)=0\qquad (y>x).
\]
Thus the value of $Tf$ at $x$ depends only on the restriction of $f$ to $(-\infty,x]$.

For $1<p<\infty$, a nonzero, nonnegative weight $w\in L^1_{\mathrm{loc}}(\R)$ belongs to the one-sided weight class $A_p^-$ if
\begin{equation}\label{eq:sawyer}
 [w]_{A_p^-}
 =\sup_{a\in\R,\,h>0}
 \left(\frac1h\int_a^{a+h} w(x)\,dx\right)
 \left(\frac1h\int_{a-h}^a w(x)^{-1/(p-1)}\,dx\right)^{p-1}
 <\infty .
\end{equation}
Sawyer \cite[Theorem~1]{Sawyer} proved that the left-sided maximal operator
\[
 M^-f(x)=\sup_{r>0}\frac1r\int_{x-r}^x |f(y)|\,dy
\]
is bounded on $L^p(w)$ if and only if $w\in A_p^-$.

For Calder\'on--Zygmund convolution kernels supported in $(0,\infty)$, Aimar, Forzani and Mart\'in-Reyes \cite[Theorem~2.1]{AFM} proved strong $L^p(w)$ bounds for $w\in A_p^-$, $1<p<\infty$, and weighted weak-$(1,1)$ bounds  for $w\in A_1^-$. Both estimates hold for the singular integral and its maximal truncation. Chill and Kr\'ol \cite{CK} proved weighted bounds for singular integrals with operator-valued kernels on the half-line under one-sided weight conditions.

In the classical two-sided theory, Hyt\"onen \cite{Hyt} proved the sharp linear $A_2$ estimate for general Calder\'on--Zygmund operators by means of a dyadic representation. Another proof, based on sparse domination, was subsequently given in \cite{LerA2}.

Returning to one-sided Calder\'on--Zygmund operators, it is natural to seek a bound in terms of $[w]_{A_p^-}$. The usual sparse domination does not directly yield such a bound. This can be seen already for \(p=2\) and a single averaging interval. Let \(I=(-1,1)\), and let \(w=N\) on \((-\infty,0)\) and \(w=1\) on \((0,\infty)\), where \(N>1\). Since \(w\) is nonincreasing, \([w]_{A_2^-}=1\). Now take \(f=\mathbf 1_{(0,1)}\). Then \(\|f\|_{L^2(w)}=1\), while
\[
A_I f=\left(\frac{1}{|I|}\int_I f\right)\mathbf 1_I
=\frac12\mathbf 1_I,
\qquad
\|A_I f\|_{L^2(w)}=\frac{\sqrt{N+1}}{2}.
\]
Thus even a single term of a sparse averaging operator can have arbitrarily large \(L^2(w)\) operator norm while \([w]_{A_2^-}=1\). The difficulty is that \(A_I\) carries input from \((0,1)\) into \((-1,0)\), where the weight is large. For the one-sided operators we consider here, the kernel condition \(K(x,y)=0\) for \(y>x\) gives \(Tf=0\) on \((-1,0)\). A sparse proof of the desired estimate must therefore take the order of the input and output variables into account.

Quantitative one-sided estimates were obtained by Mart\'in-Reyes and de la Torre \cite{MT} for maximal operators and by Riveros and Vidal \cite{RV} for singular integrals. The latter proved, among other results, a weighted weak-$(1,1)$ estimate with growth $t\log(e+t)$ in the one-sided $A_1$ characteristic, and obtained weak-$L^p$ estimates by extrapolation.

Chen, Han and Lacey~\cite{CHL} proved a sharp one-sided weighted estimate for martingale transforms. They formulated the corresponding conjecture for one-sided Calder\'on--Zygmund operators and explicitly raised the question of a sparse proof. Hyt\"onen and Ros\'en \cite{HR} proved a pointwise sparse domination for causal operators in connection with maximal regularity. The averaging regions in their bound retain some directional information, but overlap in a way that prevents the required one-sided weighted estimate.

Green, Petrov and Wick \cite{GPW} proved that for a one-sided Calder\'on--Zygmund operator on~$\R$ whose kernel satisfies the standard H\"older estimate,
\[
 \|T\|_{L^2(w)\to L^2(w)}
 \le C_T[w]_{\Asaw}\log\bigl(e+[w]_{\Asaw}\bigr).
\]
They reduced the norm estimate to two-weight testing and bounded the testing constants using an extrapolated weak-type estimate.

In this paper we establish a form of sparse domination that preserves the order of the input and output variables. This allows us to remove the logarithmic factor in the estimate of Green, Petrov and Wick and to obtain the sharp dependence on $[w]_{A_p^-}$ for every $1<p<\infty$.

\begin{theorem}\label{thm:weighted}
Let $T$ be a one-sided Calder\'on--Zygmund operator on $\R$ whose kernel has a Dini modulus of continuity. For every $1<p<\infty$, $w\in A_p^-$, and $f\in L^p(w)$,
\begin{equation}\label{eq:weighted}
 \|Tf\|_{L^p(w)}
 \le C_{T,p}\,[w]_{A_p^-}^{\max\{1,\,1/(p-1)\}}\,\|f\|_{L^p(w)} .
\end{equation}
For each $p$ the exponent in \eqref{eq:weighted} is optimal for this class of operators.
\end{theorem}

As in the classical $A_2$ theorem, it suffices to prove \eqref{eq:weighted} for $p=2$. The one-sided extrapolation theorem of Riveros and Vidal \cite{RVextra}, stated in Section~\ref{sec:prelim}, then gives \eqref{eq:weighted} for every $1<p<\infty$. The linear $L^2(w)$ estimate settles the one-sided $A_2$ conjecture of Chen, Han and Lacey \cite{CHL} on the line. Reflection gives the corresponding estimate for the opposite orientation.

The linear $A_2^-$ estimate follows from the bilinear inequality below, which we derive from the sparse bound in Lemma~\ref{lem:sparse}. For locally integrable $f,g$ on $\R$, define
\begin{equation}\label{eq:B}
 \B(f,g)(t)=\sup_{r>0}
 \left(\frac1r\int_{t-r}^{t}|f(x)|\,dx\right)
 \left(\frac1r\int_t^{t+r}|g(x)|\,dx\right).
\end{equation}

\begin{theorem}\label{thm:bilinear}
If $T$ is as in Theorem~\ref{thm:weighted}, then for all bounded compactly supported $f,g$ on~$\R$,
$$
 \int_{\R}|Tf(x)|\,|g(x)|\,dx
 \le C_T\int_{\R}\B(f,g)(t)\,dt .
$$
\end{theorem}

Both averages in \eqref{eq:B} use the same radius. Their intervals are therefore adjacent halves of a single interval, so the one-sided weight characteristic can be extracted before taking the supremum in $r$. The proof of Theorem~\ref{thm:bilinear} has two parts. At each stage of a sparse recursion we may replace $T$ by $f\mapsto hT(f/h)$ for a positive nonincreasing step function $h$. The weak-type constants are uniform in $h$, and $h$ cancels in every child remainder. This permits a separate choice of $h$ on each parent. A geometric inequality on the line then converts the optimized product of averages into an average of $\sqrt{\B(f,g)}$.

The paper is organized as follows. Section 2 collects the preliminary facts. In Section 3 we prove Theorems \ref{thm:weighted} and \ref{thm:bilinear}.

\vskip 2mm
After this paper appeared on arXiv, the author learned that Wu and Xie \cite{WX} had independently obtained the same sharp weighted bound, as well as mixed weighted estimates, by a different method based on dyadic testing. For Hölder-continuous kernels, they also established a one-sided dyadic representation theorem.

\section{Preliminaries}\label{sec:prelim}
We assume that $T$ is a Calder\'on--Zygmund operator on $\R$ with a Dini-continuous kernel $K$ satisfying the additional condition $K(x,y)=0$ for $y>x$. In particular, $T$ is bounded on $L^2(\R)$. For compactly supported $f\in L^2(\R)$ and almost every $x$ outside its support,
\[
 Tf(x)=\int_{\R}K(x,y)f(y)\,dy.
\]
Let $\omega:[0,1]\to[0,\infty)$ be a continuous, nondecreasing, subadditive modulus with $\omega(0)=0$ satisfying the Dini condition
\[
 \|\omega\|_{\mathrm{Dini}}=\int_0^1\omega(t)\,\frac{dt}{t}<\infty.
\]
The kernel satisfies the size estimate
\[
 |K(x,y)|\le \frac{C_K}{|x-y|},\qquad x\ne y,
\]
and, for $x\ne y$ and $|h|\le |x-y|/2$, the smoothness estimate
\[
 |K(x+h,y)-K(x,y)|+|K(x,y+h)-K(x,y)|
 \le \frac{1}{|x-y|}\,\omega\!\left(\frac{|h|}{|x-y|}\right).
\]

The maximal truncation of $T$ satisfies
\[
 T_*f(x)
 =\sup_{\varepsilon>0}\left|\int_{|x-y|>\varepsilon}K(x,y)f(y)\,dy\right|
 =\sup_{\varepsilon>0}\left|\int_{y<x-\varepsilon}K(x,y)f(y)\,dy\right|,
\]
since $K(x,y)=0$ for $y>x$.

By the classical theory \cite[Ch. 8.2]{Grafakos}, both \(T\) and its maximal truncation \(T_*\) map \(L^1(\mathbb R)\) boundedly into \(L^{1,\infty}(\mathbb R)\).

We recall the diagonal case of the quantitative extrapolation theorem of Riveros and Vidal \cite[Theorem~4.1]{RVextra}.

\begin{theorem}[Riveros--Vidal]\label{thm:extra}
Let $1<p_0<\infty$ and $\gamma\ge0$. Suppose that a sublinear operator $S$ on $C_c^\infty(\R)$ satisfies
\[
 \|Sf\|_{L^{p_0}(v)}\le C_0[v]_{A_{p_0}^-}^{\gamma}\|f\|_{L^{p_0}(v)}
 \qquad(v\in A_{p_0}^-).
\]
Then for every $1<p<\infty$, every $w\in A_p^-$ and every $f\in C_c^\infty(\R)$,
\[
 \|Sf\|_{L^p(w)}
 \le C_{p,p_0,\gamma}\,C_0\,
 [w]_{A_p^-}^{\gamma\max\{1,\,(p_0-1)/(p-1)\}}\|f\|_{L^p(w)} .
\]
\end{theorem}

Riveros and Vidal formulate their theorem for $A_{p,q}^+$. Taking $q_0=p_0$ and $q=p$ gives a result for $A_p^+$, and reflection $x\mapsto-x$ gives the statement above.

\section{Proof of Theorems \ref{thm:weighted} and \ref{thm:bilinear}}

We first prove the bilinear estimate in Theorem~\ref{thm:bilinear}. We then use it to deduce the weighted estimate in Theorem~\ref{thm:weighted} and prove that the exponent is optimal.

\subsection{Uniform estimates for monotone conjugates}
In this section we conjugate $T$ by multiplication by a positive nonincreasing step function $h$, obtaining the operator $T_hf=hT(f/h)$. We assume that $h$ has finitely many jumps and is constant on both exterior rays. In particular, both $h$ and $1/h$ are bounded, with bounds allowed to depend on $h$. Following the approach from \cite{LerPoint}, consider the associated grand maximal operator defined by
\[
 \mathcal M_{T_h}f(x)=\sup_{P\ni x}\esssup_{\xi\in P}
       \big|T_h(f\ind_{\R\setminus3P})(\xi)\big|.
\]
The interval $3P$ is concentric with $P$ and has three times its length.

\begin{lemma}\label{lem:weak}
For bounded compactly supported $f$ and almost every $x$,
\begin{align}
 |T_hf(x)|&\le |Tf(x)|+T_*f(x),\label{eq:Th}\\
 \mathcal M_{T_h}f(x)&\le 2T_*f(x)+C\bigl(C_K+\|\omega\|_{\mathrm{Dini}}\bigr)Mf(x).\label{eq:MT}
\end{align}
Consequently, both $T_h$ and $\mathcal M_{T_h}$ satisfy weak-$(1,1)$ estimates with constant $C_T$, uniformly in $h$.
\end{lemma}

\begin{proof}
Put $b=1/h$ and let $d_j=b(a_j+)-b(a_j-)\ge0$ be the jump of $b$ at $a_j$. Since $b$ is constant on the left exterior ray, we have, almost everywhere,
\[
 b(y)=b(-\infty)+\sum_j d_j\ind_{[a_j,\infty)}(y).
\]
Fix $x$ distinct from the jump points. For each $j$, the value of $\ind_{[a_j,\infty)}(x)$ is $1$ if $a_j<x$ and $0$ if $a_j>x$. Hence
\[
 \ind_{[a_j,\infty)}(y)-\ind_{[a_j,\infty)}(x)
 =\begin{cases}
   \ind_{[a_j,\infty)}(y)-1=-\ind_{(-\infty,a_j)}(y), & a_j<x,\\
   \ind_{[a_j,\infty)}(y), & a_j>x.
 \end{cases}
\]
Multiplying by $d_j$ and summing over $j$, we obtain
\[
 b(y)-b(x)
 =-\sum_{a_j<x}d_j\ind_{(-\infty,a_j)}(y)
   +\sum_{a_j>x}d_j\ind_{[a_j,\infty)}(y).
\]
In each term the indicated half-line is separated from $x$, so we may use the kernel representation there. For almost every such $x$ we obtain
\begin{align*}
 T(f\ind_{(-\infty,a_j)})(x)
 &=\int_{y<a_j}K(x,y)f(y)\,dy &&(a_j<x),\\
 T(f\ind_{[a_j,\infty)})(x)
 &=\int_{y\ge a_j}K(x,y)f(y)\,dy=0 &&(a_j>x),
\end{align*}
where the last equality follows from $K(x,y)=0$ for $y>x$. Since $h(x)b(x)=1$, linearity now gives
\begin{align*}
 T_hf(x)-Tf(x)
 &=h(x)\,T\bigl((b-b(x))f\bigr)(x)\\
 &=-h(x)\sum_{a_j<x}d_j\int_{y<a_j}K(x,y)f(y)\,dy .
\end{align*}
For $a_j<x$, take $\varepsilon=x-a_j>0$ in the definition of $T_*$ to get
\[
 \left|\int_{y<a_j}K(x,y)f(y)\,dy\right|
 =\left|\int_{y<x-\varepsilon}K(x,y)f(y)\,dy\right|
 \le T_*f(x).
\]
Finally, $\sum_{a_j<x}d_j=b(x)-b(-\infty)$ and $b(-\infty)>0$. Hence
\[
 |T_hf(x)-Tf(x)|
 \le h(x)\bigl(b(x)-b(-\infty)\bigr)T_*f(x)
 \le h(x)b(x)T_*f(x)=T_*f(x),
\]
which proves \eqref{eq:Th}.

To prove \eqref{eq:MT}, fix an interval $P\ni x$ and write $\ell=|P|$ and $a=\inf 3P$. For almost every $\xi\in P$, the kernel support condition gives
\[
 T_*(f\ind_{\R\setminus3P})(\xi)
 =\sup_{\varepsilon>0}\left|\int_{y<\min\{a,\xi-\varepsilon\}}K(\xi,y)f(y)\,dy\right|
 =\sup_{s\le a}\left|\int_{y<s}K(\xi,y)f(y)\,dy\right|.
\]
For $\xi\in P$ we have
\[
 \operatorname{dist}\bigl(\xi,\operatorname{supp}(f\ind_{\R\setminus3P})\bigr)\ge |P|.
\]
Thus the kernel representation from Section~\ref{sec:prelim} applies at almost every such $\xi$. The resulting integral is the term $s=a$ in the preceding supremum, so
\[
 \big|T(f\ind_{\R\setminus3P})(\xi)\big|
 =\left|\int_{y<a}K(\xi,y)f(y)\,dy\right|
 \le T_*(f\ind_{\R\setminus3P})(\xi).
\]
Using this inequality in \eqref{eq:Th}, we obtain
\begin{align*}
 |T_h(f\ind_{\R\setminus3P})(\xi)|
 &\le |T(f\ind_{\R\setminus3P})(\xi)|+T_*(f\ind_{\R\setminus3P})(\xi)\\
 &\le 2T_*(f\ind_{\R\setminus3P})(\xi)
 =2\sup_{s\le a}\left|\int_{y<s}K(\xi,y)f(y)\,dy\right|.
\end{align*}
For $s\le a$, the integral with $K(x,y)$ is a truncation at distance $x-s>0$. Hence
\[
 \left|\int_{y<s}K(\xi,y)f(y)\,dy\right|
 \le T_*f(x)+\int_{y<a}|K(\xi,y)-K(x,y)|\,|f(y)|\,dy .
\]
On $y<a$ we have $x-y,\xi-y\ge\ell$ and $|x-\xi|\le\ell$. The size estimate on $\ell\le x-y<2\ell$ and the smoothness estimate on $2^k\ell\le x-y<2^{k+1}\ell$, $k\ge1$, give
\begin{align*}
 &\int_{y<a}|K(\xi,y)-K(x,y)|\,|f(y)|\,dy\\
 &\quad\le \frac{2C_K}{\ell}\int_{x-2\ell}^x |f(y)|\,dy
 +\sum_{k=1}^\infty\frac{\omega(2^{-k})}{2^k\ell}
       \int_{x-2^{k+1}\ell}^x |f(y)|\,dy\\
 &\quad\le \left(4C_K+2\sum_{k=1}^\infty\omega(2^{-k})\right)Mf(x).
\end{align*}
Since $\omega$ is nondecreasing,
\[
 \sum_{k=1}^\infty \omega(2^{-k})
 \le \frac{1}{\log 2}\sum_{k=1}^\infty
       \int_{2^{-k}}^{2^{1-k}}\omega(t)\,\frac{dt}{t}
 =\frac{\|\omega\|_{\mathrm{Dini}}}{\log 2}.
\]
Taking the essential supremum over $\xi\in P$ and then the supremum over $P\ni x$ proves \eqref{eq:MT}. The weak estimates follow from those for $T,T_*$ and $M$.
\end{proof}

\subsection{Sparse domination by the local coefficients}
For a bounded interval $I$, write $\avg{u}{I}=|I|^{-1}\int_I u$ and denote its left and right halves by $I^-$ and $I^+$, respectively.

Let $\mathcal H(I)$ be the set of positive nonincreasing step functions on $I$ with finitely many jumps. Every such function extends to one of the functions in Lemma~\ref{lem:weak} by constant continuation at the endpoints. For $f,g\in L^1(I)$, set
\begin{equation}\label{eq:gamma}
 \gamma_I(f,g)=\inf_{h\in\mathcal H(I)}
    \bigl(\avg{|f|h}{I}\avg{|g|/h}{I}\bigr)^{1/2}.
\end{equation}
The coefficient records the order of the supports, even when they are disjoint. For $f=\ind_{I^+}$ and $g=\ind_{I^-}$, take $h=N>1$ on $I^-$ and $h=1$ on $I^+$. The product of the averages in \eqref{eq:gamma} is $1/(4N)$, so letting $N\to\infty$ gives $\gamma_I(\ind_{I^+},\ind_{I^-})=0$. Interchanging the two values of $h$ would make it increasing. For the reversed pair $f=\ind_{I^-}$ and $g=\ind_{I^+}$, every admissible $h$ satisfies $h(y)\ge h(x)$ for $y\in I^-$ and $x\in I^+$. Hence
\[
 \avg{|f|h}{I}\avg{|g|/h}{I}
 =\frac{1}{|I|^2}\int_{I^+}\int_{I^-}\frac{h(y)}{h(x)}\,dy\,dx
 \ge\frac{|I^-||I^+|}{|I|^2}=\frac14 .
\]
Equality holds for $h\equiv1$, so $\gamma_I(\ind_{I^-},\ind_{I^+})=1/2$. This is the order in which an input at $y$ can contribute to the pairing with a test function at $x$, since $K(x,y)=0$ for $x<y$.

A family $\Sfam$ of intervals is $\eta$-sparse if there are pairwise disjoint measurable sets $E_Q\subset Q$ such that $|E_Q|\ge\eta|Q|$ for every $Q\in\Sfam$. The dyadic subintervals of an arbitrary interval $Q_0$ are obtained by successive bisections.

\begin{lemma}\label{lem:sparse}
Let $f,g$ be bounded and compactly supported, and let $Q_0$ contain their supports. There is a $1/2$-sparse family $\Sfam$ of dyadic subintervals of $Q_0$ for which
\begin{equation}\label{eq:sparse}
 \int_{\R}|Tf|\,|g|
 \le C_T
       \sum_{Q\in\Sfam}|Q|\,\gamma_{3Q}(f,g)^2 .
\end{equation}
\end{lemma}

\begin{proof}
For each dyadic subinterval $I$ of $Q_0$, including $Q_0$ itself, write
\[
 L(I)=\int_I |T(f\ind_{3I})|\,|g|.
\]
Since $Q_0$ contains the supports of $f$ and $g$, we have
\[
 \int_{\R}|Tf|\,|g|=L(Q_0).
\]

We may assume $L(Q_0)>0$. Let $C_T$ be $48$ times a common positive upper bound for the weak-$(1,1)$ norms of $T_h$ and $\mathcal M_{T_h}$, uniform in $h$ as in Lemma~\ref{lem:weak}. Choose $\varepsilon>0$ such that
\[
 6C_T\varepsilon |Q_0|\le \tfrac12 L(Q_0).
\]
By \eqref{eq:gamma}, we can choose $h\in\mathcal H(3Q_0)$ with
\[
 \avg{|f|h}{3Q_0}\avg{|g|/h}{3Q_0}
 \le \gamma_{3Q_0}(f,g)^2+\varepsilon .
\]
Extend $h$ to $\R$ as above, set $U=fh\ind_{3Q_0}$, and put
\[
 \lambda=C_T\avg{|f|h}{3Q_0},\qquad
 E=Q_0\cap\bigl(\{|T_hU|>\lambda\}\cup
                        \{\mathcal M_{T_h}U>\lambda\}\bigr).
\]
If $U=0$ almost everywhere, then $E$ is empty up to a null set. Otherwise $\lambda>0$, and summing the two weak-type estimates gives
\[
 |E|\le 2\,\frac{C_T}{48}\frac{\|U\|_1}{\lambda}
      =\frac{|3Q_0|}{24}=\frac{|Q_0|}{8}.
\]

Take the maximal dyadic subintervals $P\subset Q_0$ satisfying $|P\cap E|>|P|/4$. They cover $E$ up to a null set. Maximality and the factor two between a parent and a child give
\[
 \sum_P|P|\le4|E|\le |Q_0|/2,\qquad |P\cap E|\le |P|/2.
\]
For each $P$, choose $z\in P\setminus E$. By the definition of $\mathcal M_{T_h}$,
\[
 \esssup_{x\in P}|T_h(U\ind_{\R\setminus3P})(x)|
 \le \mathcal M_{T_h}U(z)\le\lambda.
\]
Thus for almost every $x\in P$, splitting $U$ into its parts on $3P$ and on $\R\setminus3P$ gives
\[
 |T_hU(x)|\le |T_h(U\ind_{3P})(x)|+\lambda
 = h(x)|T(f\ind_{3P})(x)|+\lambda,
\]
where the equality follows from $U=fh\ind_{3Q_0}$ and $3P\subset 3Q_0$.

On $Q_0\setminus\bigcup_P P$ we have $|T_hU|\le\lambda$ almost everywhere, since the children cover $E$ up to a null set. Using $T_hU=hT(f\ind_{3Q_0})$ and the disjointness of the children, we obtain
\begin{align}
 L(Q_0)
 &=\int_{Q_0\setminus\bigcup_P P}|T_hU|\frac{|g|}{h}
     +\sum_P\int_P |T_hU|\frac{|g|}{h}\notag\\
 &\le \lambda\int_{Q_0\setminus\bigcup_P P}\frac{|g|}{h}
     +\sum_P\left(\lambda\int_P\frac{|g|}{h}
                  +\int_P |T(f\ind_{3P})|\,|g|\right)\notag\\
 &=\lambda\int_{Q_0}\frac{|g|}{h}+\sum_P L(P)\notag\\
 &\le C_T |3Q_0|\avg{|f|h}{3Q_0}\avg{|g|/h}{3Q_0}
             +\sum_P L(P)\notag\\
 &\le 3C_T |Q_0|\bigl(\gamma_{3Q_0}(f,g)^2+\varepsilon\bigr)
             +\sum_P L(P).\label{eq:one-step}
\end{align}
The last line uses the choice of $h$ and $|3Q_0|=3|Q_0|$.

To estimate each remainder $L(P)$, we now apply the same construction with $P$ in place of $Q_0$. We choose a new multiplier on $3P$ with the same $\varepsilon$. The construction uses only $f\ind_{3P}$ and $g\ind_P$, so it applies whether or not $P$ contains the original supports. Denoting the selected children of $P$ by $R$, we obtain
\[
 L(P)\le 3C_T |P|\bigl(\gamma_{3P}(f,g)^2+\varepsilon\bigr)
        +\sum_R L(R),\qquad \sum_R |R|\le |P|/2.
\]

We repeat this step on each successive generation. The resulting family $\Sfam$ is $1/2$-sparse, since the children of each $Q$ have total length at most $|Q|/2$. Each application of \eqref{eq:one-step} contributes an error $3C_T\varepsilon |Q|$. Since the total length is at most halved from one generation to the next, generation $n$ has total length at most $2^{-n}|Q_0|$, counting $Q_0$ as generation zero. Thus the errors over all generations sum to at most
\[
 3C_T\varepsilon\sum_{Q\in\Sfam}|Q|
 \le 3C_T\varepsilon\sum_{n=0}^{\infty}2^{-n}|Q_0|
 =6C_T\varepsilon |Q_0|.
\]
The sum of the remainders at generation $n$ tends to zero by the same length bound and the estimate
\[
 L(P)\le \|T\|_{2\to2}\|f\ind_{3P}\|_2\|g\ind_P\|_2
 \le \sqrt3\,\|T\|_{2\to2}\|f\|_\infty\|g\|_\infty |P|.
\]
Summing the recursive inequality therefore gives
\[
 L(Q_0)\le 3C_T\sum_{Q\in\Sfam}|Q|\gamma_{3Q}(f,g)^2
              +6C_T\varepsilon |Q_0|.
\]
By the choice of $\varepsilon$, the last term is at most $L(Q_0)/2$. Moving it to the left proves \eqref{eq:sparse}.
\end{proof}

\subsection{An interval inequality for the local coefficient}

Since $\gamma_I(f,g)$ and $\B(f,g)$ depend only on $|f|$ and $|g|$, we may assume $f,g\ge0$ in the interval estimates below. We shall prove
\begin{equation}\label{eq:interval}
 \gamma_I(f,g)\le \frac{C}{|I|}\int_I
      \sqrt{\B(f\ind_I,g\ind_I)(t)}\,dt.
\end{equation}
The first lemma treats inputs separated by a prescribed point. The second applies this estimate to pairs of neighboring intervals in a partition chosen according to the $f$-mass.

\begin{lemma}\label{lem:cut}
Let $J=(a,b)$ and $a<c<b$. For nonnegative integrable $f,g$ supported on $J$,
\begin{equation}\label{eq:cut}
 \left(\int_a^c f\right)^{1/2}\left(\int_c^b g\right)^{1/2}
 \le C\int_a^b\sqrt{\B(f,g)(t)}\,dt .
\end{equation}
\end{lemma}

\begin{proof}
By restriction and homogeneity, we may assume that $f$ and $g$ are supported on $(a,c)$ and $(c,b)$, respectively, and that each has integral $1$. For each $t\in(a,b)\setminus\{c\}$, take $r(t)=4|t-c|$. Since each of the two integrals on the right is at most $1$,
\[
 \sqrt{\B(f,g)(t)}
 \ge \frac{1}{r(t)}\left(\int_{t-r(t)}^t f\right)\left(\int_t^{t+r(t)} g\right) .
\]

We integrate this inequality with respect to $t$ over $(a,b)$, omitting the single point $c$. Since $f$ is supported on $(a,c)$ and $g$ on $(c,b)$, we obtain
\begin{align*}
 \int_a^b\sqrt{\B(f,g)(t)}\,dt
 &\ge \int_a^b\frac{1}{r(t)}
       \left(\int_{t-r(t)}^t f(y)\,dy\right)
       \left(\int_t^{t+r(t)} g(x)\,dx\right)dt\\
 &=\int_a^b\!\int_a^c\!\int_c^b
       \frac{f(y)g(x)}{r(t)}
       \ind_{\{t-r(t)<y<t<x<t+r(t)\}}\,dx\,dy\,dt .
\end{align*}
The integrand is nonnegative. By Tonelli's theorem, the last triple integral equals
\[
 \int_a^c\!\int_c^b f(y)g(x)
 \left(\int_{\{t\in(y,x):\,t-r(t)<y,\ x<t+r(t)\}}
             \frac{dt}{r(t)}\right)dx\,dy .
\]

To estimate the inner integral, fix $a<y<c<x<b$ and put $d=x-y$. For $t\in(y,x)$ with $|t-c|\ge d/4$, we have $d\le r(t)\le 4d$. Since $t-y<d$ and $x-t<d$, every such $t$ belongs to the domain of the inner integral. Removing $(c-d/4,c+d/4)$ from $(y,x)$ leaves a set of length at least $d/2$. Hence
\[
 \int_{\{t\in(y,x):\,t-r(t)<y,\ x<t+r(t)\}}\frac{dt}{r(t)}
 \ge \frac{\bigl|(y,x)\setminus(c-d/4,c+d/4)\bigr|}{4d}
 \ge \frac18 .
\]
It follows that $\int_a^b\sqrt{\B(f,g)(t)}\,dt
\ge \frac18\int_a^c f(y)\,dy\int_c^b g(x)\,dx=\frac18$.
This proves \eqref{eq:cut} with $C=8$.
\end{proof}

\newpage

\begin{lemma}\label{lem:pool}
Inequality \eqref{eq:interval} holds for nonnegative $f,g\in L^1(I)$ on every bounded interval~$I$.
\end{lemma}

\begin{proof}
Let $a=x_0<x_1<\cdots<x_n=b$ be a partition of $I=(a,b)$. For any $u_1,\ldots,u_n>0$, the function
\[
 h=\sum_{j=1}^n u_j\ind_{(a,x_j)}
\]
is positive and nonincreasing on $I$, and $h\ge u_j$ on $(x_{j-1},x_j)$. By the arithmetic--geometric mean inequality and \eqref{eq:gamma},
\[
 2|I|\gamma_I(f,g)
 \le \int_a^b fh+\int_a^b g/h
 \le \sum_{j=1}^n\left(u_j\int_a^{x_j}f+\frac{1}{u_j}\int_{x_{j-1}}^{x_j}g\right).
\]
Taking the infimum in each $u_j$ separately gives
\begin{equation}\label{eq:partition}
 |I|\gamma_I(f,g)\le \sum_{j=1}^n\left(\int_a^{x_j} f\right)^{1/2}\left(\int_{x_{j-1}}^{x_j} g\right)^{1/2} .
\end{equation}

If $\int_a^b f=0$, the assertion is immediate. Otherwise choose the partition so that \[
 \int_a^{x_j} f=2^{j-n}\int_a^b f,\qquad 1\le j\le n.
\] Such points exist by continuity of $x\mapsto\int_a^x f$. For $j\ge2$, we have $\int_{x_{j-2}}^{x_{j-1}} f\ge \tfrac14\int_a^{x_j} f$. Lemma~\ref{lem:cut} on $(x_{j-2},x_j)$ with cut point $x_{j-1}$ therefore gives
\begin{align*}
 \left(\int_a^{x_j} f\right)^{1/2}\left(\int_{x_{j-1}}^{x_j} g\right)^{1/2}
 &\le 2\left(\int_{x_{j-2}}^{x_{j-1}} f\right)^{1/2}\left(\int_{x_{j-1}}^{x_j} g\right)^{1/2}
 \\
 &\le 16\int_{x_{j-2}}^{x_j}\sqrt{\B(f\ind_I,g\ind_I)(t)}\,dt .
\end{align*}
Each point of $I$ belongs to at most two of these intervals. The first term in \eqref{eq:partition} is at most $2^{(1-n)/2}\bigl(\int_a^b f\bigr)^{1/2}\bigl(\int_a^b g\bigr)^{1/2}$. Summing and letting $n\to\infty$ proves \eqref{eq:interval}.
\end{proof}

\begin{proof}[Proof of Theorem~\ref{thm:bilinear}]
Set $U=\sqrt{\B(f,g)}$. The inequality $\B(f,g)\le Mf\,Mg$ implies $U\in L^2$. For the family in Lemma~\ref{lem:sparse}, Lemma~\ref{lem:pool} gives
\[
 \gamma_{3Q}(f,g)\le C\avg U{3Q}.
\]
If $E_Q\subset Q$ are the pairwise disjoint sparse sets, then $MU(t)\ge\avg U{3Q}$ for $t\in E_Q$. By the $L^2$ boundedness of $M$, it follows that
\[
 \sum_{Q\in\Sfam}|Q|\gamma_{3Q}(f,g)^2
 \le C\sum_{Q\in\Sfam}\int_{E_Q}(MU)^2
 \le C\|MU\|_2^2
 \le C\int_{\R}\B(f,g).
\]
Combining this estimate with \eqref{eq:sparse} completes the proof.
\end{proof}

\subsection{The weighted estimate}

\begin{proof}[Proof of the norm estimate in Theorem~\ref{thm:weighted}]
We first take $p=2$ and set $A=[w]_{\Asaw}$. For $\varepsilon>0$ set $\rho=w+\varepsilon$ and $\sigma=1/\rho$. Both weights are positive and locally integrable on $\R$. For any two adjacent halves $I^-,I^+$, the inequalities $\sigma\le w^{-1}$ and $\varepsilon\sigma\le1$ give
\[
 \avg{\sigma}{I^-}\avg{\rho}{I^+}
 =\avg{\sigma}{I^-}\avg{w}{I^+}+\varepsilon\avg{\sigma}{I^-}
 \le A+1 .
\]
Thus $[\rho]_{\Asaw}\le A+1\le 2A$.

For a locally finite positive Borel measure $\mu$ on $\R$, let
\[
 M_\mu h(t)=\sup_{J\ni t,\,\mu(J)>0}\frac1{\mu(J)}\int_J |h|\,d\mu ,
\]
where $J$ ranges over bounded closed intervals. We will use that $M_{\mu}$ is bounded on $L^2(\mu)$ with an absolute constant \cite{Sjogren}. We apply this to $d\mu=\sigma\,dx$ and $d\mu=\rho\,dx$, writing $M_\sigma$ and $M_\rho$ for the two operators.

Fix bounded compactly supported $f,g$ and put $I^-=(t-r,t)$ and $I^+=(t,t+r)$. Write $\avg{h}{J,\mu}=\mu(J)^{-1}\int_J h\,d\mu$ for a weighted average. Then
\begin{align*}
 \avg{|f|}{I^-}\avg{|g|}{I^+}
 &=\avg{\sigma}{I^-}\avg{\rho}{I^+}
   \avg{|f|/\sigma}{I^-,\sigma}\avg{|g|/\rho}{I^+,\rho}\\
 &\le 2A\,M_\sigma(f/\sigma)(t)\, M_\rho(g/\rho)(t).
\end{align*}
Taking the supremum in $r$ and integrating in $t$, we obtain
\begin{align*}
 \int_{\R}\B(f,g)
 &\le 2A\,\|M_\sigma(f/\sigma)\|_{L^2(\sigma)}
             \|M_\rho(g/\rho)\|_{L^2(\rho)}\\
 &\le C A\,\|f\|_{L^2(\rho)}\|g\|_{L^2(\sigma)} .
\end{align*}

Theorem~\ref{thm:bilinear} and $L^2$ duality now give
$\|Tf\|_{L^2(\rho)}\le C_T A\|f\|_{L^2(\rho)}$. Since $w\le\rho$,
\[
 \|Tf\|_{L^2(w)}^2
 \le C_T^2 A^2\left(\|f\|_{L^2(w)}^2+\varepsilon\|f\|_2^2\right).
\]
Let $\varepsilon\downarrow0$ and use the density of bounded compactly supported functions in $L^2(w)$ to obtain Theorem \ref{thm:weighted} in the case $p=2$. Applying Theorem~\ref{thm:extra} with $p_0=2$ and $\gamma=1$ gives the required estimate for every $1<p<\infty$.
\end{proof}

\subsection{Optimality of the exponent}
We first construct an operator that forces the power $1/(p-1)$. Let $0\le\varphi\le1$ be smooth, compactly supported in $(-1/2,1/2)$ and equal to $1$ on $[-1/4,1/4]$. Define
\[
 T_0 f(x)=\begin{cases}
 \displaystyle \frac1x\int_{\R}\varphi(y/x)f(y)\,dy,&x>0,\\[4pt]
 0,&x\le0.
 \end{cases}
\]
On the support of its kernel, $x>0$, $y<x$ and $x/2\le x-y\le 3x/2$. Differentiation gives the size bound $C|x-y|^{-1}$ and first-derivative bounds $C|x-y|^{-2}$. At points with $x=0$ and $y\ne0$ the kernel vanishes in a neighborhood. Finally, $|T_0 f(x)|\le C Mf(x)$, which proves the unweighted $L^2$ bound. Thus $T_0$ satisfies the assumptions of Theorem~\ref{thm:weighted} with $\omega(t)=Ct$.

Fix $1<q<\infty$ and $0<\varepsilon<1/2$. Set
\[
 w_\varepsilon(x)=|x|^{(q-1)(1-\varepsilon)},\qquad
 f_\varepsilon(x)=x^{-1+\varepsilon}\quad(0<x<1),
\]
with $f_\varepsilon=0$ elsewhere. Then
\begin{equation}\label{eq:power-char}
 [w_\varepsilon]_{A_q^-}\asymp_q\varepsilon^{-(q-1)},
 \qquad \|f_\varepsilon\|_{L^q(w_\varepsilon)}^q=1/\varepsilon .
\end{equation}
Indeed, $w_\varepsilon^{1-q'}(x)=|x|^{-1+\varepsilon}$, and the halves of $(-1,1)$ give the lower bound for the characteristic. For the upper bound, the ratio of the largest and smallest values of $w_\varepsilon$ on $I$ is at most $2^{q-1}$ if $\operatorname{dist}(I,0)\ge |I|$. Otherwise $I\subset(-2|I|,2|I|)$ and
\[
 \avg{w_\varepsilon}{I^+}\le (2|I|)^{(q-1)(1-\varepsilon)},
 \qquad
 \avg{w_\varepsilon^{1-q'}}{I^-}\le
 \frac{4(2|I|)^\varepsilon}{\varepsilon |I|}.
\]
These estimates give \eqref{eq:power-char}. For $0<x<1$, positivity gives
\[
 T_0 f_\varepsilon(x)\ge \frac1x\int_0^{x/4}y^{-1+\varepsilon}\,dy
 =\frac{4^{-\varepsilon}}{\varepsilon} f_\varepsilon(x).
\]
One may first truncate $f_\varepsilon$ to $(a,1)$ and let $a\downarrow0$. Consequently,
\begin{equation}\label{eq:hardy-lower}
 \|T_0\|_{L^q(w_\varepsilon)\to L^q(w_\varepsilon)}
 \gtrsim\varepsilon^{-1}
 \asymp_q [w_\varepsilon]_{A_q^-}^{1/(q-1)} .
\end{equation}
Taking $q=p$ proves sharpness for $1<p\le2$.

For $p>2$ take $q=p'$ and put $Rf(x)=f(-x)$. The operator $T_1=RT_0^*R$ is again a one-sided Calder\'on--Zygmund operator, since taking the adjoint and reflecting each reverse the kernel orientation. Set
\[
 v_\varepsilon(x)=w_\varepsilon(-x)^{1-q'}=|x|^{-1+\varepsilon}.
\]
Reflection interchanges the two halves of every interval, so \eqref{eq:sawyer} gives $[v_\varepsilon]_{A_p^-}=[w_\varepsilon]_{A_q^-}^{1/(q-1)}$. Weighted duality and \eqref{eq:hardy-lower} now yield
\[
 \|T_1\|_{L^p(v_\varepsilon)\to L^p(v_\varepsilon)}
 =\|T_0\|_{L^q(w_\varepsilon)\to L^q(w_\varepsilon)}
 \gtrsim_p [v_\varepsilon]_{A_p^-}.
\]
This proves sharpness of the linear power for $p>2$. Since both operators have nonnegative kernels, their sum $T_0+T_1$ gives a single example realizing the lower bounds over the full range $1<p<\infty$.

\section*{Acknowledgement}
The author used ChatGPT to explore mathematical ideas, develop arguments,
and revise the exposition. The author takes full responsibility for the
results and proofs presented in this paper.

\enlargethispage{2\baselineskip}

\end{document}